\documentclass[10pt,reqno]{amsart}

\usepackage[T1]{fontenc}
\usepackage{lmodern}
\usepackage[expansion=false]{microtype}
\usepackage[paper=letterpaper,textwidth=6.1in,textheight=8.7in,centering]{geometry}
\usepackage{mathtools,amssymb}
\usepackage[shortlabels]{enumitem}
\usepackage{needspace}
\usepackage{xcolor}
\usepackage[hyphens]{url}
\usepackage[colorlinks,citecolor=green!50!black,linkcolor=red!50!black,urlcolor=blue!80!black]{hyperref}
\usepackage[capitalise]{cleveref}

\hypersetup{pdftitle={Finite generation in cohomology of Artin stacks},pdfauthor={Ayan Nath}}
\newtheorem{theorem}{Theorem}[section]
\newtheorem{proposition}[theorem]{Proposition}
\newtheorem{lemma}[theorem]{Lemma}
\newtheorem{corollary}[theorem]{Corollary}
\newtheorem{question}[theorem]{Question}
\theoremstyle{definition}
\newtheorem{remark}[theorem]{Remark}

\crefname{question}{Question}{Questions}
\AddToHook{env/proposition/begin}{\crefalias{theorem}{proposition}}
\AddToHook{env/lemma/begin}{\crefalias{theorem}{lemma}}
\AddToHook{env/corollary/begin}{\crefalias{theorem}{corollary}}
\AddToHook{env/question/begin}{\crefalias{theorem}{question}}
\AddToHook{env/remark/begin}{\crefalias{theorem}{remark}}

\newcommand{\colonequals}{\coloneqq}
\newcommand{\inj}{\hookrightarrow}
\newcommand{\isoto}{\xrightarrow{\sim}}
\newcommand{\surj}{\twoheadrightarrow}
\newcommand{\ol}{\overline}
\newcommand{\ZZ}{\mathbf Z}
\newcommand{\QQ}{\mathbf Q}
\newcommand{\CC}{\mathbf C}
\renewcommand{\AA}{\mathbf A}
\newcommand{\GG}{\mathbf G}
\newcommand{\PP}{\mathbf P}
\newcommand{\Gm}{\GG_{\mathrm m}}
\newcommand{\Ga}{\GG_{\mathrm a}}
\newcommand{\HH}{\mathrm H}
\newcommand{\Dcb}{D^b_c}
\newcommand{\red}{\mathrm{red}}
\newcommand{\RsheafHom}{\mathrm R\mathcal{H}\!om}
\newcommand{\pH}{{}^p\mathcal H}
\newcommand{\Rf}{\mathrm Rf}

\DeclareMathOperator{\Spec}{Spec}
\DeclareMathOperator{\Sym}{Sym}
\DeclareMathOperator{\Ext}{Ext}
\DeclareMathOperator{\GL}{GL}
\DeclareMathOperator{\Fr}{Fr}
\DeclareMathOperator{\Gr}{Gr}
\DeclareMathOperator{\IC}{IC}
\DeclareMathOperator{\End}{End}

\begin{document}

\title[Finite generation in cohomology of stacks]{Finite generation in cohomology of Artin stacks}

\author{Ayan Nath}
\address{Massachusetts Institute of Technology, Cambridge, MA, USA}
\email{ayannath@mit.edu}

\date{December 20th, 2026}

\begin{abstract}
    Let $X$ be an Artin stack of finite type over an algebraically closed field $k$ with quasi-affine diagonal, and let $\ell$ be a prime invertible in $k$. We prove that the Yoneda algebra $\Ext^*_X(\IC_X,\IC_X)$ of the intersection complex of $X$ is a finitely generated $\QQ_\ell$-algebra and is left and right noetherian. In particular, if $X$ is smooth, then $\HH^*(X,\QQ_\ell)$ is finitely generated, which answers a question of Hansen in this case. We also give examples of a singular $X$ with affine diagonal and of a smooth $X$ with proper diagonal for which $\HH^*(X,\QQ_\ell)$ is not finitely generated.
\end{abstract}

\maketitle

\section{Introduction}

Let $k$ be an algebraically closed field, and let $\ell$ be a prime invertible in $k$. The cohomology of an Artin stack of finite type over $k$ is often infinite-dimensional, as one sees already for $\HH^*(B\Gm,\QQ_\ell)=\QQ_\ell[c_1]$, where $c_1$ has degree $2$. One can still ask if it is finitely generated as an algebra, and Hansen did so for stacks with affine diagonal:

\begin{question}[\cite{Han}]\label{q:hansen}
    Let $X$ be an Artin stack of finite type over $k$ with affine diagonal. Is $\HH^*(X,\QQ_\ell)$ a finitely generated $\QQ_\ell$-algebra?
\end{question}

If $X=[W/G]$, where $W$ is an algebraic space of finite type and $G$ is an affine algebraic group, then the answer is yes: for any faithful representation $G\inj\GL_N$, $\HH^*(X,\QQ_\ell)$ is a finite module over $\HH^*(B{\GL}_N,\QQ_\ell)=\QQ_\ell[c_1,\dots,c_N]$ (see \cref{prop:chern}, and \cite[\S4]{IZ} for torsion coefficients). In this paper, we show that the answer is yes if $X$ is smooth, and no in general.

Note that $\HH^*(X,\QQ_\ell)=\Ext^*_X(\QQ_\ell,\QQ_\ell)$. For singular $X$, we replace $\QQ_\ell$ by the intersection complex $\IC_X$, normalized to be perverse. Let $\Dcb(X,\QQ_\ell)$ denote the bounded constructible derived category of $X$. Our main result is the following:

\begin{theorem}\label{thm:ic}
    Let $X$ be an Artin stack of finite type over $k$ with quasi-affine diagonal. Then the Yoneda algebra $\Ext^*_X(\IC_X,\IC_X)$ of $\IC_X$ is a finitely generated $\QQ_\ell$-algebra and is left and right noetherian. Moreover, for every $K\in\Dcb(X,\QQ_\ell)$, $\Ext^*_X(\IC_X,K)$ is a finitely generated right module over this algebra, and $\Ext^*_X(K,\IC_X)$ is a finitely generated left module.
\end{theorem}

In general, this algebra is not graded-commutative, for example if $X$ is the union of two lines meeting at a point. If $X$ is smooth of dimension $d$ (a locally constant function on $X$), then $\IC_X=\QQ_\ell[d]$, so $\Ext^*_X(\IC_X,\IC_X)=\HH^*(X,\QQ_\ell)$ and $\Ext^*_X(\IC_X,K[d])=\HH^*(X,K)$. Thus, we get:

\begin{corollary}
    Let $X$ be a smooth Artin stack of finite type over $k$ with quasi-affine diagonal. Then $\HH^*(X,\QQ_\ell)$ is a finitely generated $\QQ_\ell$-algebra, and $\HH^*(X,K)$ is finite over it for every $K\in\Dcb(X,\QQ_\ell)$.
\end{corollary}

The same holds if $X$ is rationally smooth, i.e., if $\IC_X$ is a shift of $\QQ_\ell$ on each connected component.

Our counterexample to \cref{q:hansen} for singular $X$ is the classifying stack of the standard example of a non-isotrivial torus over a nodal curve \cite[expos\'e~X, \S1.6]{SGA3}. Over the nodal cubic curve, the same construction gives a torus which has no projective equivariant compactification \cite[Theorem~1.4]{Nat}. We also show that \cref{thm:ic} can fail for smooth stacks with proper diagonal:

\needspace{4\baselineskip}
\begin{theorem}\label{thm:examples}\leavevmode
    \begin{enumerate}[(i),leftmargin=2.2em]
        \item Let $C$ be the affine nodal curve obtained from $\AA^1_k$ by identifying two points $a$ and $b$, and let $E$ be the torus over $C$ obtained from $\Gm^2$ over $\AA^1_k$ by glueing the fibers over $a$ and $b$ along the automorphism $(u,v)\mapsto(u,uv)$. Then the classifying stack $X=B_CE$ has affine diagonal. The even part of $\HH^*(X,\QQ_\ell)$ is a polynomial ring on a class of degree $2$, $\HH^i(X,\QQ_\ell)$ is one-dimensional for odd $i$, and the product of a class of odd degree and a class of positive degree is zero.
        \item Let $C=\PP^1_\CC\setminus\{0,1,\infty\}$, and let $E\to C$ be the Legendre family of elliptic curves, given by $y^2=x(x-1)(x-t)$ for $t\in C$. Then $X=B_CE$ is smooth with proper diagonal. For $i>0$, $\HH^i(X,\QQ_\ell)$ is nonzero if and only if $i$ is odd, and products of classes of positive degree are zero.
    \end{enumerate}
    In both cases, $\HH^*(X,\QQ_\ell)$ is not finitely generated.
\end{theorem}

Note that by \cref{thm:ic}, the Yoneda algebra of $\IC_X$ is finitely generated for $X$ as in (i).

\subsection*{Main ideas}
We say that a vector bundle $V$ on $X$ is {\em faithful} if the stabilizer $G_x$ acts faithfully on $V_x$ for every geometric point $x$. If $X$ has a faithful vector bundle of rank $N$, then the corresponding morphism $X\to B{\GL}_N$ is representable, and the Leray spectral sequence shows that $\HH^*(X,K)$ is finite over $\HH^*(B{\GL}_N,\QQ_\ell)$ for every $K\in\Dcb(X,\QQ_\ell)$ (\cref{prop:chern}).

However, $X$ need not have a faithful vector bundle: the stack in \cref{thm:examples}(i) does not, since its cohomology ring is not finitely generated. What we do have, by a theorem of Rydh \cite{Ryd}, is an immersion $W\inj\PP_X(\mathcal F)$ over $X$, where $W\to X$ is a smooth atlas and $\mathcal F$ is a coherent sheaf on $X$. If $\mathcal F$ happens to be a vector bundle, then it is faithful, because $G_x$ acts freely on the fiber $W_x\subset\PP(\mathcal F_x)$. In general, $\mathcal F$ is a vector bundle only over a dense open substack (if $X$ is reduced, as we may assume), so we construct a projective morphism $f\colon Y\to X$ which is an isomorphism over a dense open substack, together with a vector bundle quotient $V$ of $f^*\mathcal F$ of the same generic rank, and we show that $V$ is faithful (\cref{thm:modification}).

By the decomposition theorem, $\IC_X$ is a direct summand of $\Rf_*\IC_Y$. (This is why we work with $\IC_X$: in general, $\QQ_\ell$ is not a direct summand of $\Rf_*\QQ_\ell$.) By the above, $\Ext^*_X(\Rf_*\IC_Y,K)$ is finite over a polynomial ring, which acts via the Chern classes of $V$. This action need not preserve the direct summand $\Ext^*_X(\IC_X,K)$, because Chern classes need not commute with the projection to $\IC_X$. This fails, for instance, for the class of the exceptional divisor of the blowup of a point in the plane. However, the action factors through the Yoneda algebra of $\Rf_*\IC_Y$, so $\Ext^*_X(\Rf_*\IC_Y,K)$ is a noetherian module over this algebra, and it follows formally that $\Ext^*_X(\IC_X,K)$ is a noetherian module over the Yoneda algebra of $\IC_X$.

\subsection*{Conventions}
\begin{itemize}[leftmargin=1.8em]
    \item Unless stated otherwise, all stacks are quasi-separated Artin stacks of finite type over $k$. For a geometric point $x$ of a stack $X$, $G_x$ denotes its automorphism group scheme.
    \item The category $\Dcb(X,\QQ_\ell)$ is obtained by inverting $\ell$ in the bounded constructible $\ZZ_\ell$-adic derived category of Liu and Zheng \cite[Definition~7.1.1 and \S7.4]{LZ}, which agrees with that of Laszlo and Olsson \cite[\S7.7]{LZ}. See \cite[\S\S7.2--7.5]{LZ} for the six operations and Verdier duality, and \cite[\S8.3]{LZ} for the perverse t-structure. We write $D_X$ for the Verdier duality functor on $\Dcb(X,\QQ_\ell)$. For $K\in\Dcb(X,\QQ_\ell)$, we write $\pH^i(K)$ for the $i$th cohomology of $K$ with respect to the perverse t-structure; it is a perverse sheaf on $X$. We fix an isomorphism $\QQ_\ell(1)\simeq\QQ_\ell$ and ignore Tate twists.
    \item Suppose that $X$ is reduced. Let $j\colon U\inj X$ be a dense open substack which is smooth over $k$, and let $d$ be its dimension (a locally constant function on $U$). The {\em intersection complex} of $X$ is $\IC_X\colonequals j_{!*}\QQ_\ell[d]$, which does not depend on $U$. For general $X$, we set $\IC_X\colonequals\IC_{X_\red}$, using $\Dcb(X,\QQ_\ell)=\Dcb(X_\red,\QQ_\ell)$. Up to a shift, the formation of $\IC_X$ commutes with smooth pullback \cite[\S4 and Lemma~6.2]{LOP}. Since Verdier duality exchanges $j_!$ and $\mathrm Rj_*$, we have $D_X\IC_X\simeq\IC_X$. Restriction to $U$ gives an isomorphism $\End(\IC_X)\simeq\End(\QQ_\ell[d])=\HH^0(U,\QQ_\ell)$.
\end{itemize}

\subsection*{Acknowledgments}
I thank Bjorn Poonen and Ashutosh Roy Choudhury for useful discussions, and David Hansen for comments on a preliminary draft. This work was supported in part by National Science Foundation grant DMS-2101040 and by Simons Foundation grant \#402472 to Bjorn Poonen.

\subsection*{AI usage}
ChatGPT 5.6 Sol suggested the proof of \cref{lem:ic-summand}, the use of Totaro's representation in \cref{rem:totaro}, and the example of \cref{thm:examples}(ii). Claude Opus 5.5 was used to polish the manuscript.

\section{Chern classes of faithful bundles}

Let $V$ be a vector bundle of rank $N$ on a stack $X$, with corresponding morphism $g\colon X\to B{\GL}_N$, and let $\Fr(V)=X\times_{B{\GL}_N}\Spec k$ be its frame bundle. Recall that $V$ is faithful if $G_x\to\GL(V_x)$ has trivial kernel for every geometric point $x$ of $X$. Since these kernels are the stabilizers of the geometric points of $\Fr(V)$, this means that $\Fr(V)$ is an algebraic space, i.e., that $g$ is representable.

\begin{proposition}\label{prop:chern}
    Let $V$ be a faithful vector bundle of rank $N$ on a stack $X$. Then for every $K\in\Dcb(X,\QQ_\ell)$, $\HH^*(X,K)$ is a finite module over the polynomial ring $\QQ_\ell[c_1,\dots,c_N]$, where $c_i$ has degree $2i$ and acts by cup product with the Chern class $c_i(V)$. In particular, $\HH^*(X,\QQ_\ell)$ is a finitely generated $\QQ_\ell$-algebra.
\end{proposition}

\begin{proof}
    Since $V$ is faithful, $\Fr(V)$ is an algebraic space of finite type over $k$. By smooth base change along $\Spec k\to B{\GL}_N$, the stalk of $\mathrm R^qg_*K$ is $\HH^q(\Fr(V),K|_{\Fr(V)})$, which is finite-dimensional, and zero for all but finitely many $q$. Since $\GL_N$ is connected, any constructible sheaf on $B{\GL}_N$ is constant. Indeed, its descent datum along $\Spec k\to B{\GL}_N$ is an automorphism of a constant sheaf on $\GL_N$ which is the identity at $1\in\GL_N$. Therefore, the Leray spectral sequence for $g$ is
    \[E_2^{p,q}=\HH^p(B{\GL}_N,\QQ_\ell)\otimes\HH^q(\Fr(V),K|_{\Fr(V)})\Longrightarrow\HH^{p+q}(X,K).\]
    This is a spectral sequence of modules over $\HH^*(B{\GL}_N,\QQ_\ell)=\QQ_\ell[c_1,\dots,c_N]$, where the $c_i$ are the universal Chern classes. (See \cite[Theorem~4.4]{IZ} for finite coefficients. The case of $\QQ_\ell$ follows by taking the limit, since the groups $\HH^i(B{\GL}_N,\ZZ/\ell^m)$ are free over $\ZZ/\ell^m$ of rank independent of $m$.) Since $\QQ_\ell[c_1,\dots,c_N]$ is noetherian and $E_2$ is finite over it, $E_\infty$ is also finite. As $E_\infty$ has only finitely many nonzero rows, $\HH^*(X,K)$ is finite.
\end{proof}

\section{Faithful bundles on projective modifications}

For a coherent sheaf $\mathcal F$ on a stack $X$, let $\PP_X(\mathcal F)$ be the projective bundle parametrizing invertible quotients of $\mathcal F$. Recall from \cite[Definition~8.5]{Ryd} that a morphism $Y\to X$ is {\em projective} if there is a closed immersion $Y\inj\PP_X(\mathcal F)$ over $X$ for some coherent sheaf $\mathcal F$ on $X$. Such morphisms are representable.

\begin{theorem}\label{thm:modification}
    Let $X$ be a reduced stack with quasi-affine diagonal. Then there exist a reduced stack $Y$, a projective morphism $f\colon Y\to X$ which is an isomorphism over a dense open substack of $X$, and a faithful vector bundle $V$ of constant rank on $Y$.
\end{theorem}

\begin{proof}
    Let $W\to X$ be a smooth surjection from an affine scheme $W$. It is the composition of its graph $W\to W\times_kX$, which is a base change of the diagonal of $X$, and the projection $W\times_kX\to X$, which is affine. Thus $W\to X$ is quasi-affine, and hence quasi-projective. By \cite[Theorem~8.6]{Ryd}, there is an immersion $W\inj\PP_X(\mathcal F)$ over $X$ for some coherent sheaf $\mathcal F$ on $X$.

    Since $X$ is reduced, $\mathcal F$ is locally free over a dense open substack $U\subset X$. Adding copies of the structure sheaves of the irreducible components of $X$ to $\mathcal F$ only enlarges $\PP_X(\mathcal F)$, so after shrinking $U$, we may assume that $\mathcal F|_U$ has constant rank $N$. Let $\Gr\to X$ be the Grassmannian of locally free quotients of $\mathcal F$ of rank $N$. It is projective by the Pl\"ucker embedding $\Gr\inj\PP_X(\bigwedge^N\mathcal F)$. The only locally free quotient of $\mathcal F|_U$ of rank $N$ is $\mathcal F|_U$ itself, so $\Gr\to X$ is an isomorphism over $U$. Let $Y$ be the closure of $U$ in $\Gr$ with the reduced structure, let $f\colon Y\to X$ be the projection, and let $f^*\mathcal F\surj V$ be the universal quotient on $Y$. Then $f$ is projective, and $f$ and $f^*\mathcal F\to V$ are isomorphisms over $U$.

    It remains to show that $V$ is faithful. Pulling back the immersion $W\inj\PP_X(\mathcal F)$ to $Y$, we see that $W\times_XY$ is a locally closed substack of $\PP_Y(f^*\mathcal F)$. We claim that it is contained in the closed substack $\PP_Y(V)$. This is true over $U$, since $f^*\mathcal F\to V$ is an isomorphism there. As $W\times_XY$ is smooth over $Y$ and $Y$ is reduced, $W\times_XY$ is reduced and the preimage of $U$ is dense in it. This proves the claim.

    Now let $y$ be a geometric point of $Y$. The immersion of fibers $W_y\inj\PP(V_y)$ is $G_y$-equivariant, so the kernel of $G_y\to\GL(V_y)$ acts trivially on $W_y$. But $W\times_XY$ is an algebraic space, so $G_y$ acts freely on $W_y$. Since $W_y$ is nonempty, the kernel is trivial.
\end{proof}

\section{Proof of \texorpdfstring{\cref{thm:ic}}{Theorem \ref{thm:ic}}}

We need the following consequence of the decomposition theorem. If $X$ has affine stabilizers and $k$ is $\CC$ or an algebraic closure of a finite field, it is a special case of the results of Sun \cite[Theorem~1.2]{Sun12}, \cite[Theorem~4.2.4]{Sun17}. In general, we reduce to the case of schemes. Note that a decomposition on an atlas need not descend to $X$.

\begin{lemma}\label{lem:ic-summand}
    Let $f\colon Y\to X$ be a projective morphism of reduced stacks which is an isomorphism over a dense open substack of $X$. Then $\IC_X$ is a direct summand of $\Rf_*\IC_Y$.
\end{lemma}

\begin{proof}
    Choose an $f$-ample line bundle on $Y$. We claim that cup product with the $i$th power of its first Chern class induces isomorphisms
    \[\pH^{-i}(\Rf_*\IC_Y)\isoto\pH^i(\Rf_*\IC_Y)\qquad(i\ge0).\]
    Up to shifts, everything commutes with smooth pullback, so this can be checked on a smooth atlas $W\to X$ and after extending scalars to $\ol\QQ_\ell$. Then it is the relative hard Lefschetz theorem for the projective morphism of schemes $Y\times_XW\to W$ \cite[Remark~3.3.3 and Proposition~3.3.10]{SZ}. By Deligne's criterion \cite{Del} (see \cite{VdB} for general t-structures), we get a decomposition
    \[\Rf_*\IC_Y\simeq\bigoplus_i\pH^i(\Rf_*\IC_Y)[-i].\]
    In particular, $\pH^0(\Rf_*\IC_Y)$ is a direct summand of $\Rf_*\IC_Y$.

    Let $j\colon U\inj X$ be a smooth dense open substack over which $f$ is an isomorphism, and let $d$ be its dimension. Then $\pH^0(\Rf_*\IC_Y)$ restricts to $\QQ_\ell[d]$ on $U$. Consider the image of the adjunction morphism $\pH^0(j_!\QQ_\ell[d])\to\pH^0(\Rf_*\IC_Y)$. It has no nonzero quotients supported on $X\setminus U$. We claim that it also has no nonzero subobjects supported on $X\setminus U$. As before, this can be checked on $W$ and after extending scalars to $\ol\QQ_\ell$. There, $\pH^0(\Rf_*\IC_Y)$ is semisimple by the decomposition theorem \cite[Remarks~3.3.3 and~3.3.4]{SZ}, so the image is also semisimple, and each of its subobjects is also a quotient. This proves the claim. Therefore, the image is $j_{!*}\QQ_\ell[d]=\IC_X$, and we get a morphism
    \[\IC_X\inj\pH^0(\Rf_*\IC_Y)\to\Rf_*\IC_Y\]
    which is an isomorphism over $U$. As $f$ is proper and $\IC_X$ and $\IC_Y$ are self-dual, its Verdier dual is a morphism $\Rf_*\IC_Y\to\IC_X$, which is also an isomorphism over $U$. Since $\End(\IC_X)\simeq\End(\IC_X|_U)$, the composition $\IC_X\to\Rf_*\IC_Y\to\IC_X$ is an automorphism of $\IC_X$. Hence, $\IC_X$ is a direct summand of $\Rf_*\IC_Y$.
\end{proof}

\begin{proof}[Proof of \cref{thm:ic}]
    We may assume that $X$ is reduced. Let $f\colon Y\to X$ and $V$ be as in \cref{thm:modification}, and let $N$ be the rank of $V$. Let $K\in\Dcb(X,\QQ_\ell)$. We first show that $\Ext^*_X(\Rf_*\IC_Y,K)$ is a noetherian right module over the Yoneda algebra $\Ext^*_X(\Rf_*\IC_Y,\Rf_*\IC_Y)$ of $\Rf_*\IC_Y$. As $f$ is proper, we have
    \[\Ext^*_X(\Rf_*\IC_Y,K)=\Ext^*_Y(\IC_Y,f^!K)=\HH^*\big(Y,\RsheafHom(\IC_Y,f^!K)\big).\]
    The Chern classes $c_i(V)\colon\IC_Y\to\IC_Y[2i]$ induce a homomorphism from $\QQ_\ell[c_1,\dots,c_N]$ to the Yoneda algebra of $\Rf_*\IC_Y$, and $c_i$ acts on the right-hand side by cup product with $c_i(V)$. Since $\RsheafHom(\IC_Y,f^!K)$ is bounded constructible, $\Ext^*_X(\Rf_*\IC_Y,K)$ is finite over $\QQ_\ell[c_1,\dots,c_N]$ by \cref{prop:chern}. Hence, it is noetherian over this ring, and also over the Yoneda algebra of $\Rf_*\IC_Y$.

    To pass to $\IC_X$, we use the following fact: if $M$ is a noetherian right module over a ring $R$ and $e\in R$ is an idempotent, then $Me$ is a noetherian right $eRe$-module. Indeed, if $M'\subset Me$ is an $eRe$-submodule, then
    \[(M'R)e=(M'e)Re=M'(eRe)=M',\]
    so distinct $eRe$-submodules of $Me$ generate distinct $R$-submodules of $M$. By \cref{lem:ic-summand}, $\Rf_*\IC_Y$ has an idempotent endomorphism with image $\IC_X$. Applying the above to this idempotent and to the module $\Ext^*_X(\Rf_*\IC_Y,K)$, we see that $\Ext^*_X(\IC_X,K)$ is a noetherian right module over the Yoneda algebra of $\IC_X$. Taking $K=\IC_X$, we see that this algebra is right noetherian.

    The statements for left modules follow by Verdier duality. Indeed, we have isomorphisms $\Ext^*_X(A,B)\simeq\Ext^*_X(D_XB,D_XA)$ which reverse the order of composition. Since $D_X\IC_X\simeq\IC_X$, the Yoneda algebra of $\IC_X$ is isomorphic to its opposite, and the left module $\Ext^*_X(K,\IC_X)$ corresponds to the right module $\Ext^*_X(\IC_X,D_XK)$.

    It remains to show that the Yoneda algebra of $\IC_X$ is finitely generated. Since $\IC_X$ is perverse, it has no elements of negative degree, and the elements of degree $0$ form the finite-dimensional algebra $\End(\IC_X)$. As the Yoneda algebra is right noetherian, the right ideal of elements of positive degree is generated by finitely many homogeneous elements $x_1,\dots,x_s$. Any homogeneous element of positive degree is of the form $\sum_jx_jy_j$, where each $y_j$ is homogeneous of smaller degree. By induction on the degree, $\End(\IC_X)$ and $x_1,\dots,x_s$ generate the algebra.
\end{proof}

\section{Proof of \texorpdfstring{\cref{thm:examples}}{Theorem \ref{thm:examples}}}

Let $C$ be an affine curve over $k$, and let $E\to C$ be a torus or a family of elliptic curves. Let $\pi\colon X=B_CE\to C$ be its classifying stack, and let $\mathcal L$ be the local system on $C$ with fibers $\HH^1(E_c,\QQ_\ell)$. If $E$ is a torus, then $\mathcal L$ is the sheaf of characters of $E$ tensored with $\QQ_\ell$.

\begin{lemma}\label{lem:leray}
    For all $n\ge0$, we have $\HH^{2n}(X,\QQ_\ell)=\HH^0(C,\Sym^n\mathcal L)$ and $\HH^{2n+1}(X,\QQ_\ell)=\HH^1(C,\Sym^n\mathcal L)$, compatibly with products. The product of any two classes of odd degree is zero.
\end{lemma}

\begin{proof}
    We first compute $\mathrm R^n\pi_*\QQ_\ell$. The \v{C}ech nerve of $C\to X$ is given by the fiber powers $p_i\colon E^i\to C$ of $E$ over $C$, so we have a spectral sequence
    \[\mathrm R^q(p_i)_*\QQ_\ell\Longrightarrow\mathrm R^{i+q}\pi_*\QQ_\ell.\]
    The sheaf $\mathrm R^q(p_i)_*\QQ_\ell$ is a local system with fibers $\HH^q(E_c^i,\QQ_\ell)$. This follows from smooth and proper base change if $E$ is a family of elliptic curves, and it can be checked \'etale locally if $E$ is a torus. By the K\"unneth formula, the fibers of the first page of the spectral sequence are given by the cobar complex of the Hopf algebra $\HH^*(E_c,\QQ_\ell)$. Since $\HH^*(E_c,\QQ_\ell)$ is the exterior algebra on $\HH^1(E_c,\QQ_\ell)$, whose elements are primitive, the cohomology of the cobar complex is the symmetric algebra on $\HH^1(E_c,\QQ_\ell)$ \cite[Lemma~3.1.9]{Rav}. Hence, the second page is $\Sym^*\mathcal L$, with $\mathcal L$ in bidegree $(1,1)$. For degree reasons, the spectral sequence degenerates there, so $\mathrm R^{2n}\pi_*\QQ_\ell=\Sym^n\mathcal L$ and $\mathrm R^{2n+1}\pi_*\QQ_\ell=0$.

    Since $C$ is an affine curve, $\HH^i(C,-)=0$ for $i\ge2$. Therefore, the Leray spectral sequence for $\pi$ degenerates and gives the desired isomorphisms. They are compatible with products because both spectral sequences are multiplicative. The product of two classes of odd degree lies in the second step of the Leray filtration, which is zero.
\end{proof}

\begin{proof}[Proof of \cref{thm:examples}]
    (i) Since $E\to C$ is affine and $C$ is separated, $X$ has affine diagonal. Let $\nu\colon\AA^1_k\to C$ be the normalization. The coordinates $u$ and $v$ of $\Gm^2$ form a basis of its group of characters, which we write additively. Then $\nu^*\Sym^*\mathcal L$ is the constant sheaf $\QQ_\ell[u,v]$, and $\Sym^*\mathcal L$ is obtained by glueing its fibers over $a$ and $b$ along the automorphism $\sigma$ given by $\sigma(u)=u$ and $\sigma(v)=u+v$. Identify the stalk of $\Sym^*\mathcal L$ at the node with $\QQ_\ell[u,v]$ using the point $a$. Then we have an exact sequence
    \[0\to\Sym^*\mathcal L\to\nu_*\QQ_\ell[u,v]\to(\Sym^*\mathcal L)|_{\nu(a)}\to0,\]
    where the second map is $s\mapsto\sigma(s(b))-s(a)$. On global sections, this map is $\sigma-1$. Since $\HH^1(\AA^1_k,\QQ_\ell)=0$, it follows from \cref{lem:leray} that the even and odd parts of $\HH^*(X,\QQ_\ell)$ are the kernel and the cokernel of $\sigma-1$ on $\QQ_\ell[u,v]$, with polynomials of degree $n$ in degrees $2n$ and $2n+1$, respectively. For $1\le i\le n$, we have
    \[(\sigma-1)(u^{n-i}v^i)=u^{n-i}\big((u+v)^i-v^i\big)=i\,u^{n-i+1}v^{i-1}+(\text{terms of lower degree in }v).\]
    These $n$ polynomials are linearly independent and divisible by $u$, so they span the multiples of $u$ of degree $n$. Hence, the image of $\sigma-1$ is the ideal $(u)$. As $\sigma(u)=u$, it follows by counting dimensions that the kernel is $\QQ_\ell[u]$. This proves the assertion about the even part, and the odd part is $\QQ_\ell[u,v]/(u)$, which is one-dimensional in each odd degree. The exact sequence above is compatible with multiplication by $u\in\HH^0(C,\mathcal L)$, so $u$ acts as zero on the odd part. By \cref{lem:leray}, the product of two classes of odd degree is also zero.

    (ii) Since $C$ is smooth and $E\to C$ is smooth and proper, $X$ is smooth with proper diagonal. By \cite[Lemma~16]{Sti}, the monodromy group of $\mathcal L$ is generated by
    \[\begin{pmatrix}1&2\\0&1\end{pmatrix}\qquad\text{and}\qquad\begin{pmatrix}1&0\\-2&1\end{pmatrix}\]
    in a suitable basis. (Stix computes the monodromy on the period lattice. Passing to the dual interchanges the two matrices.) The Zariski closure of this group contains all upper and lower triangular unipotent matrices, so it is $\mathrm{SL}_2$. Hence, $\HH^0(C,\Sym^n\mathcal L)=0$ for $n>0$. As $C$ has Euler characteristic $-1$ and $\Sym^n\mathcal L$ has rank $n+1$, we see that $\HH^1(C,\Sym^n\mathcal L)$ has dimension $n+1$ for $n>0$, and dimension $2$ for $n=0$. The assertions of (ii) now follow from \cref{lem:leray}.

    Finally, in both cases, $\HH^i(X,\QQ_\ell)$ is nonzero for every odd $i$, but the product of two classes of positive degree is zero whenever it has odd degree. Hence, any set of homogeneous generators of $\HH^*(X,\QQ_\ell)$ contains a class of every odd degree, so $\HH^*(X,\QQ_\ell)$ is not finitely generated.
\end{proof}

\begin{remark}\label{rem:totaro}
    In both cases of \cref{thm:examples}, $\HH^*(X,\QQ_\ell)$ is finitely generated modulo nilpotents. Totaro's work on Hilbert's fourteenth problem gives examples where this fails. In \cite[Corollary~7.1]{Tot}, Totaro constructs a $16$-dimensional representation of $\Ga^4$ over $\QQ_\ell$ whose ring of invariants is not finitely generated. The matrix entries of this representation are polynomials with integer coefficients, so the subgroup $\ZZ^4\subset\Ga^4$ preserves a lattice $\Lambda$ in the space of linear forms. As $\ZZ^4$ is Zariski dense in $\Ga^4$, it has the same ring of invariants. Now let $C$ be the curve obtained from $\AA^1_k$ by identifying four disjoint pairs of points, and let $E$ be the torus over $C$ obtained from the split torus with character lattice $\Lambda$ by glueing the fibers over the four pairs along the four generators of $\ZZ^4$. As in the proof of (i), the even part of $\HH^*(B_CE,\QQ_\ell)$ is the ring of invariants of $\ZZ^4$ in $\Sym^*(\Lambda\otimes\QQ_\ell)$, and the odd part is nilpotent. Therefore, $\HH^*(B_CE,\QQ_\ell)$ is not finitely generated modulo nilpotents.
\end{remark}

\end{document}